\documentclass[11pt,a4paper]{amsart}
\usepackage[margin=2.7cm]{geometry}
\usepackage{amsmath,amssymb,amsthm,booktabs,enumitem,url}
\usepackage{needspace}
\usepackage[hidelinks]{hyperref}
\newtheorem{theorem}{Theorem}[section]
\newtheorem{proposition}[theorem]{Proposition}
\newtheorem{lemma}[theorem]{Lemma}
\newtheorem{corollary}[theorem]{Corollary}
\newtheorem{conjecture}[theorem]{Conjecture}
\newtheorem{result}[theorem]{Result}
\theoremstyle{remark}
\newtheorem{remark}[theorem]{Remark}
\numberwithin{equation}{section}
\newcommand{\F}{\mathbb{F}}
\newcommand{\Z}{\mathbb{Z}}
\newcommand{\Tr}{\operatorname{Tr}}
\setlist{itemsep=2pt,topsep=3pt}

\begin{document}

\title[Counterexamples to the multiplier conjecture]{Counterexamples to the multiplier conjecture for abelian difference sets}

\author{Tao Feng}
\address{School of Mathematical Sciences, Zhejiang University, Hangzhou, China}
\email{tfeng@zju.edu.cn}

\author{Lihong Kang}
\address{School of Mathematical Sciences, Zhejiang University, Hangzhou, China}
\email{12635024@zju.edu.cn}

\author{Lukas K\"olsch}
\address{Department of Mathematics, University of South Florida, St.\ Petersburg, FL, United States}
\email{lukas.koelsch.math@gmail.com}

\author{Bernhard Schmidt}
\address{Division of Mathematical Sciences, School of Physical and Mathematical Sciences, Nanyang Technological University, Singapore 637371}
\email{bernhard@ntu.edu.sg}

\author{Qing Xiang}
\address{Department of Mathematics and Shenzhen International Center for Mathematics, Southern University of Science and Technology, Shenzhen, China}
\email{xiangq@sustech.edu.cn}

\begin{abstract}
The multiplier conjecture, which goes back to Hall and Ryser (1951), asserts that every prime $p$ dividing the order
$n=k-\lambda$ of an abelian $(v,k,\lambda)$ difference set $D$, but not the group order $v$, is a multiplier of $D$.
We disprove it by constructing five infinite families of counterexamples in noncyclic groups, all with $\gcd(v,n)>1$.
They are the first new infinite parameter families of abelian difference sets since those of Davis and Jedwab and of
Chen in 1997.
The counterexamples suggest a replacement for the conjecture.
We call $p$ a \emph{torsion multiplier} of $D$ if the image of $D$ under $g\mapsto pg$ is $UD$ for a torsion unit $U$
of the rational group algebra. The original notion of a multiplier is the case in which $U$ is just a group
element.
For all known abelian difference sets, including our new families, every prime $p$ dividing $n$ but not $v$ is a
torsion multiplier, and we conjecture that this holds for every abelian difference set.
For $\gcd(v,n)=1$, the two conjectures are equivalent.
\end{abstract}


\maketitle

\section{Introduction}\label{s:intro}

Let $G$ be a finite abelian group of order $v$. A $(v,k,\lambda)$ \emph{difference set} in $G$ is an
element $D$ of the group ring $\Z[G]$ with coefficients $0$ and $1$ such that
\[
  DD^{(-1)} = n+\lambda G,\qquad n=k-\lambda.
\]
Here $D^{(-1)}$ is obtained from $D$ by replacing every element of $D$ by its inverse.
Equivalently, $G$ is a regular automorphism group of a symmetric
$(v,k,\lambda)$ design, as the Singer cycle is for the points and hyperplanes of a finite
classical projective space. The integer $n$ is called the \emph{order} of $D$. Throughout, we assume $0<k<v$.

Let $t$ be an integer coprime to $v$, and let
$D^{(t)}$ be the image of $D$ under the automorphism $g\mapsto tg$ of $G$. Then $D^{(t)}$ is again a difference set.
The integer $t$ is called a \emph{multiplier} of $D$ if $D^{(t)}$ is a translate of $D$.
In the group ring, the translates of $D$ are the products $gD$ with $g\in G$. Hence $t$ is a multiplier if and only if
$D^{(t)}=gD$ for some $g\in G$.
Multipliers are a powerful tool for both constructions and nonexistence results on difference sets.
For instance, Hall \cite{Hall56} discovered his difference sets modulo the primes of the form $4x^2+27$ as unions of
orbits of their multipliers. On the nonexistence side, almost all known results about the prime power conjecture for
cyclic projective planes rest on multipliers, including its verification for all orders up to $2\cdot10^{10}$
\cite{Gor22} and Peluse's asymptotic version of the conjecture \cite{Pel21}.

For every nontrivial character $\chi$ of $G$ the equation $DD^{(-1)}=n+\lambda G$ gives $|\chi(D)|^2=n$.
Thus $\chi(D)$ is a \emph{Weil number}, an algebraic integer all of whose conjugates have absolute
value $\sqrt{n}$. Gauss sums are the classical examples.
The Weil numbers $\chi(D)$ lie in $\Z[\zeta_v]$, where $\zeta_v$ is a primitive $v$th root of unity,
and the action of
the Galois group of $\mathbb{Q}(\zeta_v)$ on them transfers to the group ring $\Z[G]$.
For every integer $t$ coprime to $v$, we have $\chi(D^{(t)})=\sigma_t(\chi(D))$, where $\sigma_t$ is the automorphism
of $\mathbb{Q}(\zeta_v)$ with $\sigma_t(\zeta_v)=\zeta_v^t$. Thus $t$ is a multiplier if and only if there is a
$g\in G$ with $\sigma_t(\chi(D))=\chi(g)\chi(D)$ for all characters $\chi$ of $G$.
The basic phenomenon here is that primes $p$ with $p\mid n$ and $p\nmid v$ tend to be multipliers.
The reason is that $\sigma_t$ fixes every prime ideal above a prime $p$ if $t$ is congruent to a power of $p$ modulo
the $p$-free part of $v$.

This fact is behind the three main methods for the study of difference sets:
multipliers, self-conjugacy, and field descent. 
Multipliers are the oldest of them \cite{Hall47,HR51} and the origin of the other two. A multiplier theorem shows, under
additional assumptions, that the quotients $\sigma_p(\chi(D))/\chi(D)$ are the values $\chi(g)$ of a single $g\in G$.
Self-conjugacy and the field descent carry the same idea from the numbers $\chi(D)$ to the ideals they generate,
where no multiplier is needed. Self-conjugacy, introduced by Turyn \cite{Tur65}, uses complex conjugation in place
of $\sigma_p$.  The field descent \cite{Sch99}
uses automorphisms that fix the prime ideals above all prime divisors of $n$ at once. They change $\chi(D)$ only
by a root of unity, and this confines $\chi(D)$, up to a root of unity, to a smaller cyclotomic field.
Field descent also imposes restrictions on generators of certain principal ideals. These restrictions can be used
to prove nonprincipality and obtain lower bounds for the $p$-ranks of class groups of CM-fields \cite{Sch05}.

In his fundamental work \cite{Hall47}, Hall showed that every prime divisor of $n$ is a multiplier of a cyclic
difference set with $\lambda=1$, i.e., of a cyclic projective plane. Hall and Ryser \cite{HR51} extended this to
cyclic difference sets with arbitrary $\lambda$, and Bruck \cite{Bru55} to abelian groups:

\medskip

\begin{quote}
\textbf{First Multiplier Theorem.}
 \emph{Let $D$ be a $(v,k,\lambda)$ difference set in an abelian group and let $p$ be a prime with $p\mid n$,
 $p\nmid v$ and $p>\lambda$. Then $p$ is a multiplier of $D$.}
\end{quote}

\medskip

The stronger Second Multiplier Theorem is due to Hall
\cite{Hall56} for cyclic groups and to Menon \cite{Men60} for abelian groups.
Immediately after their proof of the First Multiplier
Theorem in \cite{HR51}, Hall and
Ryser wrote:
\begin{quote}
``The existence theorem for multipliers raises an interesting complication which does not arise in the case of the cyclic
projective plane. The restriction $p>\lambda$ was used in the derivation of Theorem~3.1. However, the authors have been
unable to show by means of an example that this restriction is an essential part of the hypothesis.''
\end{quote}
Turyn \cite{Tur64} remarked that the assumption $p>\lambda$ appeared to be unnecessary, and that there
were no known counterexamples to what he called the ``general multiplier theorem'' for abelian groups
(he meant the multiplier conjecture as given below).
McFarland \cite[p.~4]{McF70} stated the conjecture in the following form. He attributed it to Hall and Ryser, who had
formulated it for cyclic difference sets, and called it a classical unsolved problem \cite[Section~19]{McF70}.

\medskip

\begin{quote}
\textbf{Multiplier Conjecture.} 
 \emph{Let $D$ be a $(v,k,\lambda)$ difference set in an abelian group and let $p$ be a prime with $p\mid n$ and $p\nmid v$. Then $p$ is a
 multiplier of $D$.}
\end{quote}

\medskip

In his Ph.D. thesis \cite{McF70}, McFarland obtained profound results on the Multiplier Conjecture. Further cases
were settled later. Let $p$ be a prime with $p\nmid v$ and let $r\ge1$. Then $p$ is a multiplier of every abelian
difference set of order $n=2p^r$ with $p$ odd \cite{Muz98}, of order $n=3p^r$ \cite{Qiu97,Qiu02}, and of order
$n=5p^r$ if $31\nmid v$ \cite{Fen09}. See also \cite{LMS14} and the survey \cite{GS16}, according to which the
conjecture is known to hold in about $65$ percent of the cases with $v<10^6$.
However, McFarland also showed that the analogue of the conjecture fails for elements $F$ of
the integral group ring with $FF^{(-1)}=m^2$, and wrote: ``Perhaps this casts some doubt on the multiplier
conjecture.'' This statement was a major motivation for the authors to search for counterexamples.

In this paper we show that the Multiplier Conjecture is false in general (Theorem~\ref{t:A}).
All our counterexamples lie in noncyclic groups, and the conjecture remains open for cyclic groups.
Our counterexamples are the first abelian difference sets with
$\gcd(v,n)>1$ and a prime divisor of $n$ that does not divide $v$. 
In particular, their parameters are new, and these are the first new infinite parameter families 
of abelian difference sets since those of Davis and Jedwab
\cite{DJ97} and of Chen \cite{Che97}, both published in 1997.
Before our examples, the only known difference sets on which the Multiplier Conjecture could be tested were
those with $\gcd(v,n)=1$.

The counterexamples also suggest a replacement for the Multiplier Conjecture. If $D$ is a difference set in an
abelian group $G$ and $p$ is a prime with $p\mid n$ and $p\nmid v$, then $D^{(p)}=UD$ for a unique unit $U$ of the
rational group algebra $\mathbb{Q}[G]$, and $p$ is a multiplier of $D$ if and only if $U\in G$ (Lemma~\ref{l:U}).
We call $p$ a \emph{torsion multiplier} of $D$ if $U$ is a torsion unit, that is, a unit of finite order.
Equivalently, $\chi(D)$ and $\sigma_p(\chi(D))$ generate the same ideal for every character $\chi$ of $G$.
For all known abelian difference sets, including our new families (Theorem~\ref{t:U}), every prime divisor $p$ of
$n$ coprime to $v$ is a torsion multiplier. The \emph{Torsion Multiplier Conjecture} asserts that this holds for
every abelian difference set. For $\gcd(v,n)=1$, every torsion multiplier is a multiplier
(Theorem~\ref{t:quotient}), so the two conjectures agree in this case. We discuss the new conjecture in
Section~\ref{s:tuc}.

The counterexamples to the Multiplier Conjecture were found independently by the third author and by the other four
authors, and the smallest one, a $(765,192,48)$ difference set in $\Z_3\times\Z_{255}$, independently by the second
and by the third author.

\section{The counterexamples}\label{s:counter}

The smallest counterexample is a $(765,192,48)$ difference set in $\Z_3^2\times\Z_{85}\cong\Z_3\times\Z_{255}$ for
which $2$ is not a multiplier. It is a union of $64$ affine lines of $\F_3^2$ placed over $64$ elements of $\Z_{85}$.
Explicitly, let $L=\{7\cdot2^i,\ 111\cdot2^i:\ 0\le i\le7\}\subseteq\Z_{255}$ and
$a_0=(0,1)$, $a_1=(1,0)$, $a_2=(1,1)$, $a_3=(1,2)$. The set of all $(x,c)\in\Z_3^2\times\Z_{85}$ such that
$c\equiv j+17t\pmod{85}$ and $a_t\cdot x\equiv j\pmod 3$ for some $t\in\{0,1,2,3\}$ and $j\in L$
is such a difference set. Here $n=144$, $v=765$, $\gcd(v,n)=9$. In \cite[Table~2]{GS16} and in the La Jolla
Difference Set Repository \cite{LJ}, the existence of a $(765,192,48)$ difference set in $\Z_3\times\Z_{255}$ was
listed as open.

The parameters $(765,192,48)$ are those of a symmetric design of Ionin \cite{I98,I99}. Ionin's method produces symmetric
designs with parameters
\begin{equation}\label{e:ionin}
\Bigl(v_0\,\frac{Q^m-1}{Q-1},\ k_0Q^{m-1},\ \lambda_0Q^{m-1}\Bigr),\qquad Q=\frac{k_0^2}{n_0},\ n_0=k_0-\lambda_0,
\end{equation}
from a symmetric $(v_0,k_0,\lambda_0)$ design with a suitable group of symmetries and a balanced generalized weighing
matrix with classical parameters. Here $Q$ is required to be a prime power, and $m\ge2$ is an arbitrary integer. Ionin
obtained seven infinite families in this way \cite{I99}, with
$(v_0,k_0,\lambda_0)$ the parameters of McFarland, Spence and Davis--Jedwab difference sets, their complements, and
Hadamard difference sets of order $9\cdot4^d$; see also \cite{JP94} for an earlier family with the McFarland parameters
and \cite{K00,JKT01,MX06} for the twin designs, which have the parameters \eqref{e:ionin} with a Hadamard base.
Ma and the fourth author \cite{MS97} studied the McFarland case of these parameters, obtaining structural
and nonexistence results, but no constructions for $m\ge2$. They asked whether symmetric designs with these
parameters admit a regular automorphism group \cite[Section~3]{MS97}. Theorem~\ref{t:A} below shows that this is
the case for infinitely many of these parameters.

Throughout the paper, $\Z_j$ denotes the cyclic group of order $j$, and if $i$ divides $j$, we regard $\Z_i$ as
the subgroup of order $i$ of $\Z_j$.

Our main construction (Theorem~\ref{t:main}) can be viewed as a group-invariant version of Ionin's method.
It starts from a $(v_0,k_0,\lambda_0)$ difference set $D_0$ in a group $G'\times\Z_\mu$, where $G'$ is an abelian
group. We call $D_0$ the \emph{base difference set} and write
\[
 D_0=\bigcup_{t\in\Z_\mu}B_t\times\{t\}
\]
with \emph{blocks} $B_t\subseteq G'$. The balanced generalized weighing matrix is replaced by a relative
difference set $R$ with classical parameters, and each block $B_t$ is shifted along a cyclic subgroup $W_t$
of $G'$ as $R$ prescribes. The counterexamples are the sets
\begin{equation}\label{e:E}
  E=\bigcup_{t\in\Z_\mu}\ \bigcup_{(\sigma,a)\in R}\bigl(B_t+\theta_t(\sigma)\bigr)\times\{t+a\}
  \ \subseteq\ G'\times\Z_{\mu h},
\end{equation}
where $h=(Q^m-1)/(Q-1)$, the relative difference set $R$ lies in $\Z_\tau\times\Z_{\mu h}$ for a suitable integer
$\tau$, and $\theta_t:\Z_\tau\to G'$ is a homomorphism with image $W_t$.
The essential new condition is that each block is equidistributed over the cosets of
$W_t$. The result is a difference set with parameters \eqref{e:ionin} in $G'\times\Z_{\mu h}$.
Thus the construction keeps $G'$ and enlarges $\Z_\mu$ to $\Z_{\mu h}$.
The symmetric designs developed from these difference sets are instances of Ionin's general construction
\cite{I98,I99}. The new feature is that they admit a regular abelian automorphism group.

We apply the construction to five families of base difference sets, which are described in
Section~\ref{s:fam}. In all five families, the base parameters and the parameter $Q$ are recovered from
the data in Table~\ref{tab:fam} by
\[
 v_0=|G'|\mu,\qquad n_0=s^2,\qquad k_0=sP,\qquad
 \lambda_0=s(P-s),\qquad Q=P^2.
\]
For the first four families, $q$ is an odd prime, $d\ge1$, and
$r=(q^{d+1}-1)/(q-1)$, with $q=3$ for Sp and Sp$^c$.
For Had, put $q=3$ and $u=3^\alpha$ with $\alpha\ge2$.
When $P$ is a prime power, we use $p$ to denote its prime divisor.
The superscript $c$ refers to complementation of the base
difference set, not of the resulting difference set.

\begin{table}[ht]
\centering
\begin{tabular}{@{}lllll@{}}
\toprule
family & $G'$ & $\mu$ & $s$ & $P$\\
\midrule
McF & $\Z_q^{d+1}$ & $r+1$ & $q^d$ & $r$\\
McF$^c$ & $\Z_q^{d+1}$ & $r+1$ & $q^d$ & $q^{d+1}+q-1$\\
Sp & $\Z_3^{d+1}$ & $r$ & $3^d$ & $(3^{d+1}+1)/2$\\
Sp$^c$ & $\Z_3^{d+1}$ & $r$ & $3^d$ & $3^{d+1}-2$\\
Had & $\Z_u^2$ & $4$ & $u$ & $2u-\varepsilon$\\
\bottomrule
\end{tabular}
\medskip
\caption{The five families. Here $q$ is an odd prime and $d\ge1$, with $q=3$ for Sp and Sp$^c$;
for Had, $u=3^\alpha$, $\alpha\ge2$, and $\varepsilon=\pm1$.}\label{tab:fam}
\end{table}

\begin{theorem}\label{t:A}
Consider one of the families in Table~\ref{tab:fam}, with parameters for which $P$ is a prime power, and let $m\ge2$ be such that $q\nmid m$.
Let $p$ be the prime dividing $P$. Then there is a difference set $E$ of the form \eqref{e:E} with parameters
\[(v,k,\lambda)=\Bigl(|G'|\,\mu\,\frac{P^{2m}-1}{P^2-1},\ sP^{2m-1},\ s(P-s)P^{2m-2}\Bigr),\qquad n=s^2P^{2m-2},\]
in the group $G'\times \Z_{\mu(P^{2m}-1)/(P^2-1)}$ for which $p$ is not a multiplier.
Moreover, $p\mid n$, $p\nmid v$, and $\gcd(v,n)=|G'|>1$.
\end{theorem}

Each of the five families contains base difference sets with $P$ a prime power: $(q,d)=(3,1)$ with $P=4$ (McF) and $P=11$ (McF$^c$), $d=1$ with $P=5$
(Sp) and $P=7$ (Sp$^c$), and $u=9$ with $P=17$ and $P=19$ (Had). Since $m$ can be any integer $m\ge2$ with $q\nmid m$,
each family contains infinitely many counterexamples to the Multiplier Conjecture.  For instance, the family McF with $q=3$,
$d=1$ ($r=4$) gives difference sets with parameters $(3(16^m-1),12\cdot16^{m-1},3\cdot16^{m-1})$ in
$\Z_3^2\times\Z_{(16^m-1)/3}$ for every $m\ge2$ with $3\nmid m$; the case $m=2$ gives the $(765,192,48)$ difference set.
The family Had with $u=9$ gives the parameters of the twin designs ($\varepsilon=1$) and of the Siamese twin designs
($\varepsilon=-1$) that Janko, Kharaghani and Tonchev \cite{JKT01} obtained from a Bush-type Hadamard matrix of order $324$.
These correspond to setting the parameter $m$ of \cite[Theorems~3.6 and~3.7]{MX06} equal to $3$, and
the parameter $\ell$ there is our $m-1$.
For instance, $\varepsilon=1$ and $m=2$ give a
$(93960,44217,20808)$ difference set in $\Z_9^2\times\Z_{1160}$. Table~\ref{tab:small} lists the parameters with
$v<10^6$.
Whether a family contains infinitely
many bases with $P$ a prime power is an open question about primes of special forms (for instance, Mersenne primes in family McF
with $d=1$, and primes of the form $(3^{2^j}+1)/2$ in family Sp).
Such bases are not rare. In family McF with $d=2$, the number $P=q^2+q+1$ is prime for more than $10^8$ primes
$q\le10^{11}$ \cite[Table~1]{JZ23}, and the prime $p=P$ violating the Multiplier Conjecture is then large.

\begin{table}[ht]
\centering\small
\begin{tabular}{@{}lllll@{}}
\toprule
$(v,k,\lambda)$ & $n$ & family, data & group & $p$\\
\midrule
$(765,192,48)$ & $2^43^2$ & McF, $q=3,d=1,m=2$ & $\Z_3^2\times\Z_{85}$ & $2$\\
$(936,375,150)$ & $3^25^2$ & Sp, $d=1,m=2$ & $\Z_3^2\times\Z_{104}$ & $5$\\
$(1800,1029,588)$ & $3^27^2$ & Sp$^c$, $d=1,m=2$ & $\Z_3^2\times\Z_{200}$ & $7$\\
$(5490,3993,2904)$ & $3^211^2$ & McF$^c$, $q=3,d=1,m=2$ & $\Z_3^2\times\Z_{610}$ & $11$\\
$(28665,3584,448)$ & $2^67^2$ & McF, $q=7,d=1,m=2$ & $\Z_7^2\times\Z_{585}$ & $2$\\
$(64260,19773,6084)$ & $3^413^2$ & McF, $q=3,d=2,m=2$ & $\Z_3^3\times\Z_{2380}$ & $13$\\
$(93960,44217,20808)$ & $3^417^2$ & Had, $u=9,\varepsilon=1,m=2$ & $\Z_9^2\times\Z_{1160}$ & $17$\\
$(117288,61731,32490)$ & $3^419^2$ & Had, $u=9,\varepsilon=-1,m=2$ & $\Z_9^2\times\Z_{1448}$ & $19$\\
$(147350,121945,100920)$ & $5^229^2$ & McF$^c$, $q=5,d=1,m=2$ & $\Z_5^2\times\Z_{5894}$ & $29$\\
$(196605,49152,12288)$ & $2^{12}3^2$ & McF, $q=3,d=1,m=4$ & $\Z_3^2\times\Z_{21845}$ & $2$\\
$(219726,140625,90000)$ & $3^45^4$ & Sp$^c$, $d=2,m=2$ & $\Z_3^3\times\Z_{8138}$ & $5$\\
$(318276,219501,151380)$ & $3^429^2$ & McF$^c$, $q=3,d=2,m=2$ & $\Z_3^3\times\Z_{11788}$ & $29$\\
$(585936,234375,93750)$ & $3^25^6$ & Sp, $d=1,m=4$ & $\Z_3^2\times\Z_{65104}$ & $5$\\
\bottomrule
\end{tabular}

\medskip
\caption{The parameters of Theorem~\ref{t:A} with $v<10^6$. Column $p$: the prime violating the Multiplier Conjecture. For each of
these parameters, the La Jolla repository \cite{LJ}, accessed 5 December 2026, lists the existence of a difference set
in this group (or of its complement) as open.}\label{tab:small}
\end{table}

\section{Characters and relative difference sets}\label{s:pre}

We first make the notation of the introduction precise. Abelian groups are written additively.
For a finite abelian group $G$ we identify a subset
$A\subseteq G$ with the element $\sum_{a\in A}a$ of the group ring $\Z[G]$. In particular, we write $G$
also for the group ring element $\sum_{g\in G}g$. For an integer $t$ and $A\subseteq G$ we put
$A^{(t)}=\sum_{a\in A}ta\in\Z[G]$, where $ta$ denotes the $t$-fold multiple of $a$ in $G$.
A character $\chi$ of $G$ is a homomorphism $\chi:G\to\mathbb{C}^*$, and we extend it linearly to a ring homomorphism
$\chi:\Z[G]\to\mathbb{C}$.

Let $N$ be a subgroup of order $n$ of an abelian group $G$ of order $hn$. A $k$-subset $R$ of $G$ is a
\emph{relative difference set} with parameters $(h,n,k,\lambda)$ relative to $N$ if every element of $G\setminus N$ has
exactly $\lambda$ representations $r_1-r_2$ with $r_i\in R$ and no nonzero element of $N$ has such a representation. In
particular, $R$ meets every coset of $N$ in at most one element. The following characterisations are standard; see also
\cite{Pott95}.

\Needspace{10\baselineskip}
\begin{lemma}[{\cite[Lemmas~VI.3.12 and~VI.10.9]{BJL99}}]\label{l:inv}
Let $G$ be an abelian group of order $v$.
\begin{itemize}
\item[\textup{(a)}] A $k$-subset $D$ of $G$ is a $(v,k,\lambda)$ difference set if and only if $|\chi(D)|^2=k-\lambda$ for
every nonprincipal character $\chi$ of $G$.
\item[\textup{(b)}] Let $N$ be a subgroup of $G$ of order $n$, and write $v=hn$. 
A $k$-subset $R$ of $G$ is a 
difference set with parameters $(h,n,k,\lambda)$ relative to $N$ if and only if every nonprincipal character $\chi$ of
$G$ satisfies $|\chi(R)|^2=k$ if $\chi$ is nontrivial on $N$, and $|\chi(R)|^2=k-\lambda n$ if $\chi$ is trivial
on $N$.
\end{itemize}
\end{lemma}

The relative difference sets used in our construction are projections of the \emph{classical affine difference sets}
\cite[Theorem~2.2.12]{Pott95}. For a power $Q$ of a prime $p$ and $m\ge2$, the classical affine difference set
$\{x\in\F_{Q^m}:\Tr_{\F_{Q^m}/\F_Q}(x)=1\}$ is a relative difference set in $\F_{Q^m}^*$ relative to $\F_Q^*$. It is fixed by
$x\mapsto x^p$, since $\Tr(x^p)=\Tr(x)^p$ (see also \cite[Corollary~3.1.2]{Pott95}), and its image in the quotient of
$\F_{Q^m}^*$ by a subgroup $U$ of $\F_Q^*$ is a relative difference set relative to $\F_Q^*/U$. We state this result in a
form suitable for our construction:

\begin{lemma}[{\cite[Lemmas~VI.10.3 and~VI.12.9]{BJL99}}]\label{l:trace}
Let $Q$ be a power of a prime $p$, let $m\ge2$, $h=(Q^m-1)/(Q-1)$, and let $\tau$, $\mu$ be positive integers with
\begin{equation}\label{e:arith}
\tau\mu\mid Q-1,\qquad\gcd(\tau,\mu h)=1 .
\end{equation}
Then there is a difference set $R$ in $\Z_\tau\times \Z_{\mu h}$ relative to $\Z_\tau\times \Z_\mu$ with parameters
\[\bigl(h,\ \tau\mu,\ Q^{m-1},\ Q^{m-2}(Q-1)/(\tau\mu)\bigr)\]
and $R^{(p)}=R$.
\end{lemma}

\section{The construction}\label{s:constr}

In the following, we write $1$ for the trivial character when the ambient group is 
determined by the context. 

\Needspace{22\baselineskip}
\begin{theorem}\label{t:main}
Let $Q$ be a prime power, $m\ge2$, $h=(Q^m-1)/(Q-1)$, and let $\tau$, $\mu$ be positive integers satisfying
\eqref{e:arith}. Let $G'$ be a finite abelian group, and put
\[G_0=G'\times \Z_\mu\quad\text{and}\quad G=G'\times \Z_{\mu h}.\]
Let $R$ be a difference set in $\Z_\tau\times \Z_{\mu h}$ relative to $\Z_\tau\times \Z_\mu$ with parameters
\[\bigl(h,\ \tau\mu,\ Q^{m-1},\ Q^{m-2}(Q-1)/(\tau\mu)\bigr),\]
as given by Lemma~\textup{\ref{l:trace}}.

Suppose there are sets $B_t\subseteq G'$ and homomorphisms $\theta_t:\Z_\tau\to G'$, $t\in \Z_\mu$,
such that the following hold.
\begin{itemize}
\item[\textup{(B1)}] $D_0=\bigcup_{t\in \Z_\mu}B_t\times\{t\}$ is a $(v_0,k_0,\lambda_0)$ difference set in $G_0$ with
$k_0^2=n_0Q$, $n_0=k_0-\lambda_0$;
\item[\textup{(B2)}] every nonprincipal character of $G'$ is nonzero on at most one block $B_t$;
\item[\textup{(B3)}] if $\chi$ is a nonprincipal character of $G'$ with $\chi(B_t)\ne0$, then $\chi\circ\theta_t\ne1$.
\end{itemize}
Then
\[E=\bigcup_{t\in \Z_\mu}\ \bigcup_{(\sigma,a)\in R}\bigl(B_t+\theta_t(\sigma)\bigr)\times\{t+a\}\]
is a difference set in $G$ with parameters $\bigl(v_0h,\ k_0Q^{m-1},\ \lambda_0Q^{m-1}\bigr)$.
\end{theorem}

\begin{proof}
If $t+a=t'+a'$ with $t,t'\in \Z_\mu$ and $(\sigma,a),(\sigma',a')\in R$, then $(\sigma,a)$ and $(\sigma',a')$ lie in the same coset of $\Z_\tau\times \Z_\mu$, so
they are equal and $t=t'$. Hence the union is disjoint and $|E|=k_0Q^{m-1}$. By Lemma~\ref{l:inv}(b), for a character $\psi$ of $\Z_\tau\times \Z_{\mu h}$ we have $|\psi(R)|^2=Q^{m-1}$
if $\psi$ is nontrivial on $\Z_\tau\times \Z_\mu$, and $|\psi(R)|^2=Q^{m-1}-Q^{m-2}(Q-1)=Q^{m-2}$ if $\psi$ is nonprincipal and
trivial on $\Z_\tau\times \Z_\mu$. Let $\chi$, $\eta$ be characters of $G'$
and $\Z_{\mu h}$, respectively. Then
\[
(\chi\otimes\eta)(E)=\sum_{t\in \Z_\mu}\eta(t)\,\chi(B_t)\,\psi_t(R), 
\qquad \psi_t(\sigma,a)=\chi(\theta_t(\sigma))\,\eta(a).
\]
Note that $\psi_t$ is a character of $\Z_\tau\times \Z_{\mu h}$ for all $t$ since $\theta_t$ is a homomorphism.
If $\chi\ne1$, then by (B1) and (B2) there is exactly one $t$ with $\chi(B_t)\ne0$, so
$(\chi\otimes\eta)(E)=\eta(t)\chi(B_t)\psi_t(R)$. Here $|\chi(B_t)|^2=|(\chi\otimes\eta)(D_0)|^2=n_0$ by Lemma~\ref{l:inv}(a), and
$\psi_t$ is nontrivial on $\Z_\tau$ by (B3), so $|\psi_t(R)|^2=Q^{m-1}$. If $\chi=1$, then $\psi_t=1\otimes\eta$
for all $t$ and 
$(1\otimes\eta)(E)=(1\otimes\eta)(R)\cdot(1\otimes\eta)(D_0)$. 
If $\eta|_{\Z_\mu}\ne1$, the two factors have modulus squared $Q^{m-1}$ and $n_0$. 
If $\eta$ is nontrivial and $\eta|_{\Z_\mu}=1$, they have modulus squared $Q^{m-2}$ and $k_0^2=n_0Q$. 
So every nonprincipal character has modulus squared $n_0Q^{m-1}$ on $E$.

Since $E$ is a subset of $G$ with $|E|=k_0Q^{m-1}$, $|G|=v_0h$ and $k_0Q^{m-1}-n_0Q^{m-1}=\lambda_0Q^{m-1}$,
Lemma~\ref{l:inv}(a) shows that $E$ is a difference set with the asserted parameters.
\end{proof}

Conditions (B1) and (B2) are essentially the defining properties of a covering extended building set in the sense of
Davis and Jedwab \cite{DJ97}, with the blocks placed on the cyclic group $\Z_\mu$. Condition (B3) is the essential new
requirement: it says that $B_t$ meets every coset of the subgroup $W_t=\theta_t(\Z_\tau)$ in the same number of elements.
Indeed, (B3) says that every nonprincipal character of $G'/W_t$ vanishes on the image of $B_t$, counting multiplicities. 

\begin{remark}\label{r:variants}
Conditions (B1)--(B3) are preserved by translating the blocks independently,
i.e., by replacing each $B_t$ with $B_t+g_t$ for arbitrary $g_t\in G'$. They are also preserved by relabelling the pairs
$(B_t,\theta_t)$ whenever all block sizes are equal except possibly one.
Indeed, independent translations and relabellings preserve the moduli of
the character sums with nonprincipal $G'$-component by (B2). Translations
do not change the block sizes. If $|B_t|=b$ for $t\ne t_*$ and
$|B_{t_*}|=b+\delta$, then, for every nonprincipal character $\eta$ of
$\Z_\mu$,
\[
  \sum_{t\in \Z_\mu}|B_t|\eta(t)=\delta\eta(t_*),
\]
whose modulus is unaffected by relabelling. This size condition holds
for all five families below.
\end{remark}

\section{The five families}\label{s:fam}

Throughout this section $P$ is as in Table~\ref{tab:fam}, and we apply Theorem~\ref{t:main}
with $Q=P^2$. We first verify (B1)--(B3) for the chosen bases and then check
the arithmetic conditions \eqref{e:arith} simultaneously for all five families.
We recall the standard base constructions.

\Needspace{24\baselineskip}
\begin{result}\label{r:base}
Let $q$ be an odd prime, $d\ge1$, $r=(q^{d+1}-1)/(q-1)$ and $V=\F_q^{d+1}$.
Let $H_1,\ldots,H_r$ be the hyperplanes of $V$ over $\F_q$.
\begin{enumerate}
\item[(a)] \textup{(McFarland \cite{McF73}; see also \cite[Theorem~VI.9.2]{BJL99})}
For distinct $t_1,\ldots,t_r\in \Z_{r+1}$, the set
\[
 D_{\mathrm{McF}}=\bigcup_{i=1}^r H_i\times\{t_i\}
\]
is a difference set with parameters
$\bigl(q^{d+1}(r+1),q^dr,q^d(q^d-1)/(q-1)\bigr)$.
\item[(b)] \textup{(Spence \cite{Sp77}; see also \cite[Theorem~2.1.6]{Pott95})}
If $q=3$ and $t_1,\ldots,t_r$ are the elements of $\Z_r$, then
\[
 D_{\mathrm{Sp}}=(V\setminus H_1)\times\{t_1\}
       \ \cup\ \bigcup_{i=2}^r H_i\times\{t_i\}
\]
is a difference set with parameters
$\bigl(3^{d+1}r,3^d(r+1),3^d(3^d+1)/2\bigr)$.
\item[(c)] \textup{(Arasu, Davis, Jedwab, Sehgal \cite[Theorem~2.1]{ADJS93})}
For $u=3^\alpha$, $\alpha\ge1$, there is a difference set with parameters
$(4u^2,2u^2-u,u^2-u)$ in $\Z_u^2\times \Z_4$.
\item[(d)] The complement of a $(v,k,\lambda)$ difference set is a
$(v,v-k,v-2k+\lambda)$ difference set in the same group.
\end{enumerate}
\end{result}

\subsection{McFarland and Spence families}\label{ss:hyperplanes}
Let $q,d,r,V,H_i$ be as in Result~\ref{r:base}. Set $G'=V$ (so $G'=\Z_q^{d+1}$ as a group) and $\tau=q$,
and choose $w_i\in V\setminus H_i$ for $1\le i\le r$.
For the McFarland families let $\mu=r+1$ and let $t_0,t_1,\ldots,t_r$ be
the elements of $\Z_\mu$. For the Spence families let $q=3$, $\mu=r$, and
let $t_1,\ldots,t_r$ be the elements of $\Z_\mu$. Define the blocks as follows:
\begin{align*}
\mathrm{McF}:\quad
 &B_{t_0}=\emptyset,\qquad B_{t_i}=H_i\quad(1\le i\le r);\\
\mathrm{McF}^c:\quad
 &B_{t_0}=V,\qquad B_{t_i}=V\setminus H_i\quad(1\le i<r),\\[-2pt]
 &B_{t_r}=V\setminus(H_r+w_r);\\
\mathrm{Sp}:\quad
 &B_{t_1}=V\setminus(H_1+w_1),\qquad B_{t_i}=H_i\quad(2\le i\le r);\\
\mathrm{Sp}^c:\quad
 &B_{t_1}=H_1,\qquad B_{t_i}=V\setminus H_i\quad(2\le i\le r).
\end{align*}
For a generator $z$ of $\Z_\tau$, let $\theta_{t_i}:\Z_\tau\to V$ be the homomorphism
with $\theta_{t_i}(z)=w_i$. In the McFarland families let $\theta_{t_0}$ be trivial.
The exceptional translations in McF$^c$ and Sp ensure that the resulting difference sets do not have $p$ as a multiplier;
see Section~\ref{s:mult}.

\begin{proposition}\label{p:hyperplanes}
These four choices of blocks and homomorphisms satisfy \textup{(B1)--(B3)}
with the data of Table~\ref{tab:fam}.
\end{proposition}
\begin{proof}
Let $\chi$ be a nonprincipal character of $V$. Since $q$ is prime,
$\ker\chi=H_i$ for exactly one $i$. For every $a\in V$,
\[
 \chi(H_j+a)=
 \begin{cases}q^d\chi(a),&j=i,\\0,&j\ne i,\end{cases}
 \qquad
 \chi\bigl(V\setminus(H_j+a)\bigr)=-\chi(H_j+a).
\]
Thus $B_{t_i}$ is the unique block on which $\chi$ is nonzero, proving (B2).
Also $\chi(\theta_{t_i}(z))=\chi(w_i)\ne1$, proving (B3).

For the unshifted blocks, Result~\ref{r:base}(a), (b) and (d) gives the base
difference sets and their complements. The exceptional block translations preserve the
difference-set property by (B2) and the character criterion, as in Remark~\ref{r:variants}.
In the McFarland and Spence cases, respectively,
\[
 n_0=q^d\left(r-\frac{q^d-1}{q-1}\right)=q^{2d},\qquad
 n_0=3^d\left(r+1-\frac{3^d+1}{2}\right)=3^{2d}.
\]
Complementation preserves the order. Summing the block sizes gives $k_0=sP$
with the values of $P$ in Table~\ref{tab:fam}. Hence $n_0=s^2$,
$\lambda_0=s(P-s)$ and $k_0^2=n_0P^2$, proving (B1).
\end{proof}

\subsection{\texorpdfstring{Hadamard difference sets of order $9^\alpha$}{Hadamard difference sets of order 9 to the alpha}}
Let $u=3^\alpha$ and $G'=\Z_u^2$. For a positive integer $n$ let $\zeta_n=\exp(2\pi\sqrt{-1}/n)$. For $n\ge0$ and
$0\le k<3^n$ let $\nu_n(k)$ be the number of digits $0$ in the ternary expansion of $k$ with $n$ digits (leading zeros
included). Each ternary digit contributes a factor $-1$ to $(-1)^{\nu_n(k)}$ when it is zero
and $1$ otherwise. Consequently,
\[
  \sum_{k=0}^{3^n-1}(-1)^{\nu_n(k)}=(-1+1+1)^n=1.
\]
Thus $(3^n+1)/2$ values of $k$ have $\nu_n(k)$ even and $(3^n-1)/2$
have $\nu_n(k)$ odd. Here $\nu_0(0)=0$.
Put
\[K^+=\{0\le k<u:\ \nu_\alpha(k)\ \text{even}\},\qquad K^-=\{0\le k<u:\ \nu_\alpha(k)\ \text{odd}\},\]
so that $|K^\pm|=(u\pm1)/2$, and
\[B^\pm=\bigl\{(k(1+3y),\,y):\ k\in K^\pm,\ y\in\Z_u\bigr\}.\]
Since $1+3y$ is a unit of $\Z_u$, every element of $G'$ can be written as $(k(1+3y),y)$ with $0\le k<u$ and $y\in\Z_u$ in
exactly one way. Hence $|B^\pm|=u(u\pm1)/2$ and $B^-=G'\setminus B^+$. Note that $B^\pm$ is the union of the cosets
$(k,0)+\langle(3k,1)\rangle$, $k\in K^\pm$, of subgroups of order $u$.

\begin{lemma}\label{l:had}
Let $\chi(x,y)=\zeta_u^{ax+by}$ be a nonprincipal character of $G'$ of order $3^j$, and write
$(a,b)=3^{\alpha-j}(a',b')$ with $(a',b')\not\equiv(0,0)\pmod3$.
\begin{enumerate}
\item[(a)] If $3\nmid b'$, then $\chi(B^+)=\chi(B^-)=0$.
\item[(b)] If $b'=3b''$, let $\kappa$ be the integer with $0\le\kappa<3^{j-1}$ and $a'\kappa\equiv-b''\pmod{3^{j-1}}$. Then
$\chi(B^+)=-\chi(B^-)=\pm u\,\zeta_{3^j}^{a'\kappa}$.
\end{enumerate}
\end{lemma}
\begin{proof}
We have $\chi(B^-)=-\chi(B^+)$, as $B^-=G'\setminus B^+$. Let $0\le k<u$. The character sum of $\chi$ over the coset
$(k,0)+\langle(3k,1)\rangle$ is $u\zeta_u^{ak}$ if $\chi$ is trivial on $\langle(3k,1)\rangle$, i.e.\ if
$3ka+b\equiv0\pmod u$, and $0$ otherwise. The congruence is equivalent to $3ka'+b'\equiv0\pmod{3^j}$. It has no solution
if $3\nmid b'$, which proves (a).

Let $b'=3b''$. Then $3\nmid a'$, and the congruence holds if and only if $k\equiv\kappa\pmod{3^{j-1}}$, that is,
$k=\kappa+3^{j-1}i+3^jk'$ with $i\in\{0,1,2\}$ and $0\le k'<3^{\alpha-j}$. For these $k$ we have
$\zeta_u^{ak}=\zeta_{3^j}^{a'\kappa}\omega^{a'i}$ with $\omega=\zeta_3$, and
$\nu_\alpha(k)=\nu_{j-1}(\kappa)+\delta_i+\nu_{\alpha-j}(k')$, where $\delta_0=1$ and $\delta_1=\delta_2=0$. So, for fixed
$i$, the number of $k'$ with $k\in K^+$ is $\bigl(3^{\alpha-j}+(-1)^{\nu_{j-1}(\kappa)+\delta_i}\bigr)/2$. Since
$1+\omega^{a'}+\omega^{2a'}=0$, we conclude
\[\chi(B^+)=u\,\zeta_{3^j}^{a'\kappa}\sum_{i=0}^2\omega^{a'i}\,\frac{3^{\alpha-j}+(-1)^{\nu_{j-1}(\kappa)+\delta_i}}{2}
=-(-1)^{\nu_{j-1}(\kappa)}\,u\,\zeta_{3^j}^{a'\kappa}.\qedhere\]
\end{proof}

Let $(e_t,f_t)$ for $t=0,1,2,3$ be the bases $((1,0),(0,1))$, $((0,1),(1,0))$, $((1,0),(1,1))$, $((1,0),(1,2))$ of
$\Z_u^2$, let $\varphi_t$ be the automorphism $(x,y)\mapsto xe_t+yf_t$ of $\Z_u^2$, and identify $\{0,1,2,3\}$ with the cyclic
group $\Z_\mu$ of order $\mu=4$. For $\varepsilon=1$ put
\[B_t=\varphi_t(B^-)\ (t=0,1,2),\qquad B_3=\varphi_3(B^+),\]
and for $\varepsilon=-1$ let $B_t$ be the complement of the corresponding set. Let $\tau=u$, let $z$ be a generator of $\Z_\tau$, and let
$\theta_t:\Z_\tau\to G'$ be the homomorphism with $\theta_t(z)=e_t$, $t\in \Z_\mu$.

\begin{lemma}\label{l:hadblocks}
The sets $B_t$ and the homomorphisms $\theta_t$, $t\in \Z_\mu$, satisfy \textup{(B1)--(B3)} for $P=2u-\varepsilon$.
\end{lemma}
\begin{proof}
Let $\chi$ be a nonprincipal character of $G'$, and let $a$, $b$, $a'$, $b'$ be as in Lemma~\ref{l:had}. For
$Y\subseteq G'$ we have $\chi(\varphi_t(Y))=(\chi\circ\varphi_t)(Y)$ and $\chi(G'\setminus Y)=-\chi(Y)$, and
$\chi\circ\varphi_t$ is the character $(x,y)\mapsto\zeta_u^{a_tx+b_ty}$ with $a_t=(a,b)\cdot e_t$ and $b_t=(a,b)\cdot f_t$.
So Lemma~\ref{l:had} shows
\begin{equation}\label{e:hadchar}
|\chi(B_t)|=u\ \text{ if }\ (a',b')\cdot f_t\equiv0\pmod3,\qquad\chi(B_t)=0\ \text{ otherwise.}
\end{equation}

(B2) Modulo $3$, the vectors $f_t$ represent the four points of the projective line over $\F_3$, and $(a',b')$ is orthogonal
to exactly one of them. So, by \eqref{e:hadchar}, $\chi$ is nonzero on exactly one block.

(B1) By \eqref{e:hadchar} and (B2), we have $|(\chi\otimes\eta)(D_0)|=u$ for every character $\eta$ of $\Z_\mu$. Moreover,
for $\eta\ne1$, we have $(1\otimes\eta)(D_0)=\sum_t\eta(t)|B_t|=\varepsilon u\,\eta(3)$, because
$|B_0|=|B_1|=|B_2|=|B_3|-\varepsilon u$. As $|D_0|=\sum_t|B_t|=2u^2-\varepsilon u$, Lemma~\ref{l:inv}(a) shows that $D_0$ is
a difference set with parameters $(v_0,k_0,\lambda_0)=(4u^2,2u^2-\varepsilon u,u^2-\varepsilon u)$. Thus $n_0=u^2$ and
$k_0^2=n_0(2u-\varepsilon)^2=n_0P^2$.

(B3) For each fixed $y$, multiplication by $1+3y$ permutes $\Z_u$.
Thus every coset of $\langle(1,0)\rangle$ meets $B^\pm$ in $(u\pm1)/2$ points.
Applying $\varphi_t$ and, when necessary, taking complements shows that $B_t$
is equidistributed over the cosets of $\langle e_t\rangle=\theta_t(\Z_\tau)$.
This is equivalent to (B3).
\end{proof}

This is the family Had of Table~\ref{tab:fam}: here $n_0=s^2$ with $s=u$, and $P=2u-\varepsilon$.

\begin{remark}\label{r:had}
The blocks $B_t$ form a covering extended building set on $\Z_u^2$ in the
sense of \cite{DJ97}. Building sets with these parameters go back to
Arasu, Davis, Jedwab and Sehgal \cite{ADJS93}. Theorem~\ref{t:main} requires more than the building set
property, namely \textup{(B3)}, and Section~\ref{s:mult} requires the blocks explicitly. This is why we work
with the sets $B^\pm$.

The case $\alpha=1$ is excluded from the family Had in Table~\ref{tab:fam} for the following reason.
For $u=3$ the parameters coincide with those of Sp ($\varepsilon=1$) or Sp$^c$ ($\varepsilon=-1$) with $d=1$.
For $\varepsilon=-1$ the blocks $B_t$ of this subsection are then those of Sp$^c$. For $\varepsilon=1$, however,
they are three subgroups of order $3$ of $\Z_3^2$ and the complement of the fourth, with no translation involved.
Since $P=p=5$ acts as negation on $\Z_3^2$ and as the identity on $\Z_4$, it fixes every $B_t$ and every
$t\in\Z_4$, so \eqref{e:Ep} gives $E^{(5)}=E$, and no counterexample arises. The counterexamples with these
parameters are supplied by the family Sp, in which one block is translated (see Section~\ref{ss:hyperplanes}).
\end{remark}

\subsection{The arithmetic conditions}\label{ss:arithmetic}
\begin{lemma}\label{l:arithmetic}
For every family of Table~\ref{tab:fam}, with $\tau=q$ in the first four families
and $\tau=u$ in Had, the conditions \eqref{e:arith} hold if and only if $q\nmid m$.
\end{lemma}
\begin{proof}
The quotient $x=(P^2-1)/(\tau\mu)$ is an integer in every family:
\[
\begin{array}{c|ccccc}
\text{family}&\mathrm{McF}&\mathrm{McF}^c&\mathrm{Sp}&\mathrm{Sp}^c&\mathrm{Had}\\ \hline
x
 &\dfrac{q^d-1}{q-1}&(q-1)(q^d+1)
 &\dfrac{3^d+1}{2}&2(3^d-1)&u-\varepsilon
\end{array}
\]
In every case $\tau$ is a power of $q$, $q\nmid\mu$ and $P^2\equiv1\pmod q$.
Hence $h=1+P^2+\cdots+P^{2m-2}\equiv m\pmod q$, and
$\gcd(\tau,\mu h)=1$ if and only if $q\nmid m$.
\end{proof}

\section{Multipliers}\label{s:mult}

In this section, we show that for the difference sets of Theorem~\ref{t:A}, the prime $p$ is not a multiplier, but a
torsion multiplier.

\begin{lemma}\label{l:U}
Let $D$ be a $(v,k,\lambda)$ difference set in an abelian group $G$, and let $p$ be a prime not dividing $v$.
Then there is a unique $U\in\mathbb{Q}[G]$ with
\[
  D^{(p)}=UD.
\]
The element $U$ is a unit of $\mathbb{Q}[G]$, and $p$ is a multiplier of $D$ if and only if $U\in G$.
\end{lemma}

\begin{proof}
Since $DD^{(-1)}=n+\lambda G$ and $DG=kG$, we have
\[
  D^{-1}=\frac1n\left(D^{(-1)}-\frac{\lambda}{k}G\right).
\]
As $p\nmid v$, the map $g\mapsto pg$ induces an automorphism of $\mathbb{Q}[G]$, so $D^{(p)}$ is also a unit.
Consequently, the unique solution is the unit
\begin{equation}\label{e:Uformula}
  U=D^{(p)}D^{-1}=\frac1n\bigl(D^{(p)}D^{(-1)}-\lambda G\bigr).
\end{equation}
Finally, $D^{(p)}$ is a translate $gD$ of $D$ if and only if $U=g\in G$.
\end{proof}

Recall that a \emph{torsion unit} is a unit of finite order.

In the rest of this section, assume that $P$ is a prime power, let $p$ be its prime divisor,
and let $m\ge2$ with $q\nmid m$. Proposition~\ref{p:hyperplanes} and
Lemmas~\ref{l:hadblocks} and~\ref{l:arithmetic} verify the hypotheses of Theorem~\ref{t:main}
for the blocks of Section~\ref{s:fam}. Let $E$ be the resulting difference set in
$G=G'\times \Z_{\mu h}$, with the parameters of Theorem~\ref{t:A}.

\begin{theorem}\label{t:U}
Let $E$ be the difference set of Theorem~\ref{t:A}, constructed above in $G=G'\times\Z_{\mu h}$, and let $p$ be the
prime divisor of $P$. Then $E^{(p)}=UE$, where $U\notin G$ is a torsion unit of $\mathbb{Q}[G]$. In particular, $p$ is not
a multiplier of $E$.
\end{theorem}

Theorem~\ref{t:U} completes the proof of Theorem~\ref{t:A}.
Indeed, $p\mid n=s^2P^{2m-2}$, but $p\nmid v=|G'|\mu h$: we have $h\equiv1\pmod p$,
and every prime divisor of $|G'|\mu$ divides $\tau\mu$, which divides $P^2-1$.
Moreover, $q\nmid\mu h$ by Lemma~\ref{l:arithmetic}, and $|G'|$ divides $s^2$
in every family. Since $s$ is a power of $q$, this gives
\[
 \gcd(v,n)=|G'|>1.
\]

The rest of this section contains the proof of Theorem~\ref{t:U}. We determine the character values of $U$.
They are roots of unity, which shows that $U$ is a torsion unit, and they are not the character values of
an element of $G$. Once $E$ is constructed, this is an elementary computation. Computations of this kind are
well known for McFarland difference sets, see for instance \cite{Ger05}.

We first collect what is needed about the blocks. Let $\chi$ be a nonprincipal character of $G'$. As in the
proof of Theorem~\ref{t:main}, there is exactly one $t\in\Z_\mu$ with $\chi(B_t)\ne0$, and we denote it by $t_\chi$.
In all five families,
\begin{equation}\label{e:rootform}
  \chi(B_{t_\chi})=\pm s\,\chi(b_\chi)\quad\text{for some } b_\chi\in G'.
\end{equation}
For the first four families this is the formula in the proof of Proposition~\ref{p:hyperplanes}, and we can take
$b_\chi=w_i$ if $B_{t_\chi}=V\setminus(H_i+w_i)$ and $b_\chi=0$ otherwise. For Had, Lemma~\ref{l:had}(b), applied to
$\chi\circ\varphi_t$ with $t=t_\chi$, shows that $\chi(B_{t_\chi})$ is $\pm u$ times a root of unity whose order divides
the order of $\chi$, and every such root of unity is a value of $\chi$. Finally, let $t_*$ be the element of $\Z_\mu$
such that all blocks $B_t$ with $t\ne t_*$ have the same size, see Remark~\ref{r:variants}. Thus $t_*=t_0$ in the
McFarland families, $t_*=t_1$ in the Spence families, and $t_*=3$ for Had.

\Needspace{8\baselineskip}
\begin{lemma}\label{l:Uchar}
Let $\ell$ be a power of $p$, and let $\chi$ and $\eta$ be characters of $G'$ and $\Z_{\mu h}$, respectively. Then
\[
 (\chi\otimes\eta)(E^{(\ell)})=
 \begin{cases}
  \eta\bigl((\ell-1)t_\chi\bigr)\,\chi\bigl((\ell-1)b_\chi\bigr)\,(\chi\otimes\eta)(E) & \text{if }\chi\ne1,\\[3pt]
  \eta\bigl((\ell-1)t_*\bigr)\,(1\otimes\eta)(E) & \text{if }\chi=1.
 \end{cases}
\]
\end{lemma}
\begin{proof}
Since $p\nmid|G'|$, the set $\ell B_t=\{\ell x:x\in B_t\}$ has $|B_t|$ elements, and $\ell\theta_t(\sigma)=\theta_t(\ell\sigma)$.
Moreover, $R^{(\ell)}=R$ by Lemma~\ref{l:trace}. Hence
\begin{equation}\label{e:Ep}
E^{(\ell)}=\bigcup_{t\in\Z_\mu}\ \bigcup_{(\sigma,a)\in R}\bigl(\ell B_t+\theta_t(\sigma)\bigr)\times\{\ell t+a\},
\end{equation}
and, as in the proof of Theorem~\ref{t:main},
\[
 (\chi\otimes\eta)(E^{(\ell)})=\sum_{t\in\Z_\mu}\eta(\ell t)\,\chi(\ell B_t)\,\psi_t(R),\qquad
 \psi_t(\sigma,a)=\chi(\theta_t(\sigma))\,\eta(a).
\]
Let $\chi\ne1$. The number $\chi(\ell B_t)$ is the image of $\chi(B_t)$ under the field automorphism that raises
the roots of unity of order dividing $|G'|$ to their $\ell$th powers. Hence $\chi(\ell B_t)\ne0$ only for $t=t_\chi$,
and $\chi(\ell B_{t_\chi})=\pm s\,\chi(\ell b_\chi)$ by \eqref{e:rootform}, with the same sign as there. Thus
\[
 (\chi\otimes\eta)(E^{(\ell)})=\pm s\,\eta(\ell t_\chi)\,\chi(\ell b_\chi)\,\psi_{t_\chi}(R),\qquad
 (\chi\otimes\eta)(E)=\pm s\,\eta(t_\chi)\,\chi(b_\chi)\,\psi_{t_\chi}(R),
\]
which proves the first case. Now let $\chi=1$. Then $\psi_t=1\otimes\eta$ for all $t$, and therefore
\[
 (1\otimes\eta)(E^{(\ell)})=(1\otimes\eta)(R)\sum_{t\in\Z_\mu}|B_t|\,\eta(\ell t),\qquad
 (1\otimes\eta)(E)=(1\otimes\eta)(R)\sum_{t\in\Z_\mu}|B_t|\,\eta(t).
\]
If $\eta$ is trivial on $\Z_\mu$, the two sums are equal and $\eta((\ell-1)t_*)=1$. Otherwise $\eta^\ell$ is
nontrivial on $\Z_\mu$, too, and the two sums are $\delta\eta(\ell t_*)$ and $\delta\eta(t_*)$, with $\delta$ as in
Remark~\ref{r:variants}.
\end{proof}

The multipliers of $E$ are restricted as follows.

\begin{proposition}\label{p:mu}
Every multiplier of $E$ is congruent to $1$ modulo $\mu$. On the other hand, $E^{(Q)}=E$, so that $Q=P^2$ is a
multiplier of $E$.
\end{proposition}

\begin{proof}
For $y\in\Z_{\mu h}$ let $E_y=\{x\in G':(x,y)\in E\}$. By the first step of the proof of Theorem~\ref{t:main}, the
set $E_y$ is empty unless $y=t+a$ with $t\in\Z_\mu$ and $(\sigma,a)\in R$, and in this case $t$ and $(\sigma,a)$
are unique and $E_y=B_t+\theta_t(\sigma)$. Let $S$ be the set of all $a\in\Z_{\mu h}$ such that $(\sigma,a)\in R$
for some $\sigma$. As $R$ meets every coset of $\Z_\tau\times\Z_\mu$ in at most one element, $S$ meets every coset
of $\Z_\mu$ in at most one element.

Let $\ell$ be a multiplier of $E$, say $E^{(\ell)}=E+(g,c)$. Then $\ell E_y=g+E_{\ell y-c}$ for all
$y\in\Z_{\mu h}$. Let $y=t+a$ with $a\in S$ and $B_t\ne\emptyset$. Then $E_{\ell y-c}$ is not empty. Hence
$\ell y-c=t'+a'$ with $t'\in\Z_\mu$ and $a'\in S$, and $\ell B_t$ is a translate of $B_{t'}$. We claim that
$t'=t$. A nonprincipal character of $G'$ vanishes on $\ell B_t$ if and only if it vanishes on $B_t$, since its
values on these two sets are algebraically conjugate, and translations do not change this. So if some
nonprincipal character of $G'$ is nonzero on $B_t$, then it is nonzero on $B_{t'}$, and $t'=t$ by (B2). Otherwise
$B_t=G'$, hence $B_{t'}=G'$, and $t'=t$, because at most one block is equal to $G'$ in each family. This proves
the claim. We conclude that $\ell(t+a)-c\in t+S$ for all $a\in S$, that is, $\ell S\subseteq S+c+(1-\ell)t$.
Both sets have $|S|$ elements, and thus
\[
  \ell S=S+c+(1-\ell)t\qquad\text{for all }t\in\Z_\mu\text{ with }B_t\ne\emptyset.
\]
For two such elements $t$ and $\tilde t$ we get $S+(\ell-1)(t-\tilde t)=S$, and therefore
$(\ell-1)(t-\tilde t)=0$, as $S$ meets every coset of $\Z_\mu$ in at most one element. The block $B_t$ is
nonempty for more than $\mu/2$ elements $t$ of $\Z_\mu$, so every element of $\Z_\mu$ is a difference of two of
them. Hence $(\ell-1)x=0$ for all $x\in\Z_\mu$, that is, $\ell\equiv1\pmod\mu$.

Finally, we apply Lemma~\ref{l:Uchar} with $\ell=Q$. By \eqref{e:arith}, $\tau\mu$ divides $Q-1$, and $\tau$ is the
exponent of $G'$. Hence $(Q-1)t=0$ for all $t\in\Z_\mu$ and $(Q-1)b=0$ for all $b\in G'$, so $E^{(Q)}$ and $E$
have the same character values. This shows $E^{(Q)}=E$.
\end{proof}

\begin{proof}[Proof of Theorem~\ref{t:U}]
By Lemma~\ref{l:Uchar} with $\ell=p$, the number $\psi(U)=\psi(E^{(p)})/\psi(E)$ is a root of unity of order dividing
$N=\mu\tau$ for every character $\psi$ of $G$, since $\tau$ is the exponent of $G'$. Hence $\psi(U^N)=1$ for all $\psi$. Since an element of $\mathbb{Q}[G]$
is determined by its character values, $U^N$ is the identity of $\mathbb{Q}[G]$. Thus $U$ is a torsion unit.

It remains to show that $U\notin G$. Suppose that $U\in G$. Then $p$ is a multiplier of $E$ by Lemma~\ref{l:U}, and so is $P$, as $P$ is a power of $p$.
Hence $P\equiv1\pmod\mu$ by Proposition~\ref{p:mu}.

In the families McF and Sp$^c$, we have respectively $P=\mu-1$ and $P=2\mu-1$, while $\mu\ge4$.
In Had with $\varepsilon=-1$, we have $\mu=4$ and $P=2u+1\equiv-1\pmod4$.
In these cases $P\equiv-1\not\equiv1\pmod\mu$, a contradiction.

It remains to consider McF$^c$, Sp, and Had with $\varepsilon=1$. As $P$ is a multiplier, we have
$E^{(P)}=E+(g,c)$ for some $(g,c)\in G'\times\Z_{\mu h}$, and thus
$(\chi\otimes1)(E^{(P)})=\chi(g)\,(\chi\otimes1)(E)$ for all characters $\chi$ of $G'$.
Comparing this with Lemma~\ref{l:Uchar} for $\ell=P$ and $\eta=1$, we obtain $\chi(g)=\chi((P-1)b_\chi)$ for all
$\chi\ne1$. Here $P\equiv-1$ modulo the exponent of $G'$ by Table~\ref{tab:fam}, and hence
\begin{equation}\label{e:mult-necessary}
  \chi(g+2b_\chi)=1\qquad\text{for all }\chi\ne1.
\end{equation}

For McF$^c$ and Sp, let $H_j$ be the hyperplane whose block is translated, that is, $j=r$ for McF$^c$ and $j=1$ for Sp.
Let $i\ne j$. Every character $\chi$ with kernel $H_i$ has $b_\chi=0$, so $\chi(g)=1$ by \eqref{e:mult-necessary}.
Hence $g\in H_i$ for each of these $r-1$ hyperplanes. Their intersection
is $\{0\}$: every nonzero vector belongs to only
$(q^d-1)/(q-1)<r-1$ hyperplanes. Hence $g=0$.
For a character $\chi$ with kernel $H_j$ we have $b_\chi=w_j$, and \eqref{e:mult-necessary} gives $\chi(2w_j)=1$.
Thus $2w_j\in H_j$, contrary to $w_j\notin H_j$ and $q$ odd.

Finally, consider Had with $\varepsilon=1$, and write $g=(g_1,g_2)$. Apply Lemma~\ref{l:had}(b) to the two characters
\[
  \chi_0(x,y)=\zeta_u^x,\qquad
  \chi_1(x,y)=\zeta_u^{x-3y}.
\]
Since $\alpha\ge2$, their values on $B_0=B^-$ are respectively
$\pm u$ and $\pm u\zeta_u$. Thus $t_{\chi_0}=t_{\chi_1}=0$, and we can take $b_{\chi_0}=0$ and $b_{\chi_1}$ with $\chi_1(b_{\chi_1})=\zeta_u$,
and \eqref{e:mult-necessary} gives
\[
  g_1\equiv0\pmod u,\qquad g_1-3g_2\equiv-2\pmod u.
\]
Thus $3g_2\equiv2\pmod u$, which is impossible. Hence $U\notin G$, and this completes the proof.
\end{proof}

\begin{remark}\label{r:Uexplicit}
In the first four families, Lemma~\ref{l:Uchar} gives the torsion unit $U$ explicitly. Put $e=q^{-d-1}V$ and $e_i=q^{-d}H_i$
for $1\le i\le r$, and let $b_i=w_i$ if $B_{t_i}=V\setminus(H_i+w_i)$ and $b_i=0$ otherwise. Then
\[
  U=g_*\,e+\sum_{i=1}^r g_i\,(e_i-e),\qquad g_*=\bigl(0,(p-1)t_*\bigr),\quad g_i=\bigl((p-1)b_i,(p-1)t_i\bigr),
\]
since both sides have the same character values. In particular, the denominators of the coefficients of $U$
divide $q^{d+1}=\gcd(v,n)$. For the family McF with $q=3$, $d=1$ and $m=2$, which has parameters $(765,192,48)$,
the torsion unit $U$ has order $5$ and its coefficients are $-1/9$, $0$, $1/9$ and $2/9$.
\end{remark}

\section{The Torsion Multiplier Conjecture}\label{s:tuc}

Let $D$ be a $(v,k,\lambda)$ difference set in an abelian group $G$, let $n=k-\lambda$, and let $p$ be a prime
with $p\mid n$ and $p\nmid v$. By Lemma~\ref{l:U}, there is a unique unit $U$ of $\mathbb{Q}[G]$ with $D^{(p)}=UD$,
and $p$ is a multiplier of $D$ if and only if $U\in G$. Hence the Multiplier Conjecture asserts that $U\in G$.
We propose the following replacement of the Multiplier Conjecture.

\begin{conjecture}[Torsion Multiplier Conjecture]
Let $D$ be a $(v,k,\lambda)$ difference set in an abelian group $G$, let $n=k-\lambda$, and let $p$ be a prime
with $p\mid n$ and $p\nmid v$. 
Then $D^{(p)}=UD$ for some torsion unit $U$ of $\mathbb{Q}[G]$.
\end{conjecture}

In this section, we collect what we know about this conjecture. Throughout, $D$, $p$ and $U$ are as above,
and $\sigma_p$ denotes the automorphism of $\mathbb{Q}(\zeta_v)$ with $\sigma_p(\zeta_v)=\zeta_v^p$. Note that
$\chi(D^{(p)})=\sigma_p(\chi(D))$ for every character $\chi$ of $G$.

\begin{proposition}\label{p:forms}
The following statements are equivalent.
\begin{itemize}
\item[\textup{(a)}] $U$ is a torsion unit of $\mathbb{Q}[G]$.
\item[\textup{(b)}] $\chi(D^{(p)})/\chi(D)$ is a root of unity for every character $\chi$ of $G$.
\item[\textup{(c)}] $\chi(D)$ and $\chi(D^{(p)})$ generate the same ideal of $\Z[\zeta_v]$ for every character $\chi$ of $G$.
\item[\textup{(d)}] $\chi(U)$ is an algebraic integer for every character $\chi$ of $G$.
\end{itemize}
\end{proposition}

\begin{proof}
Recall that $\chi(U)=\chi(D^{(p)})/\chi(D)$, and that an element of $\mathbb{Q}[G]$ is determined by its character values.
Hence $U^N$ is the identity if and only if $\chi(U)^N=1$ for all $\chi$. This shows that (a) and (b) are equivalent.
Clearly, (b) implies (c), and (c) implies (d). Assume (d). Since $U$ has rational coefficients, the algebraic conjugates
of $\chi(U)$ are among the numbers $\chi'(U)$, where $\chi'$ runs over the characters of $G$. Moreover,
$|\chi'(D^{(p)})|=|\chi'(D)|$ for all $\chi'$, since $D^{(p)}$ is a difference set with the same parameters as $D$.
Thus $\chi(U)$ is an algebraic integer all of whose conjugates have absolute value $1$, and hence a root of unity by
Kronecker's theorem \cite{Kro57}.
\end{proof}

By (d), the Torsion Multiplier Conjecture says that $U$ lies in the maximal order of $\mathbb{Q}[G]$, that is, in the ring of
all $X\in\mathbb{Q}[G]$ for which every $\chi(X)$ is an algebraic integer. The Multiplier Conjecture says that $U$
lies in the smaller ring $\Z[G]$.

\begin{proposition}\label{p:integral}
The unit $U$ with $D^{(p)}=UD$ has the following properties.
\begin{itemize}
\item[\textup{(a)}] We have $nU=D^{(p)}D^{(-1)}-\lambda G$. Thus $nU\in\Z[G]$, and the coefficient of $g\in G$ in $nU$ is
$|D^{(p)}\cap(D+g)|-\lambda$.
\item[\textup{(b)}] The prime $p$ is a multiplier of $D$ if and only if $U\in\Z[G]$.
\item[\textup{(c)}] If $U$ is a torsion unit, then $\gcd(v,n)\,U\in\Z[G]$.
\end{itemize}
\end{proposition}

\begin{proof}
(a) The formula for $nU$ is \eqref{e:Uformula}. The coefficient of $g$ in
$D^{(p)}D^{(-1)}$ is the number of pairs $(x,y)\in D^{(p)}\times D$ with $x-y=g$, namely
$|D^{(p)}\cap(D+g)|$.

(b) If $p$ is a multiplier of $D$, then $U\in G$ by Lemma~\ref{l:U}. Conversely, let $U\in\Z[G]$. We have
$|\chi(U)|=1$ for all characters $\chi$ of $G$, see the proof of Proposition~\ref{p:forms}, and thus $UU^{(-1)}$ is the identity. The coefficient of the identity in
$UU^{(-1)}$ is the sum of the squares of the coefficients of $U$. Hence $U=\pm g$ for some $g\in G$. The sign is positive,
as the coefficients of $U$ sum to $1$.

(c) Let $X\in\mathbb{Q}[G]$ be such that every $\chi(X)$ is an algebraic integer. By the inversion formula, $v$ times
the coefficient of $g$ in $X$ is $\sum_\chi\chi(X)\overline{\chi(g)}$, which is a rational algebraic integer. Hence
$vX\in\Z[G]$. By Proposition~\ref{p:forms}, this applies to $X=U$. Together with (a) we get $\gcd(v,n)\,U\in\Z[G]$.
\end{proof}

Thus the two conjectures can differ only through the primes dividing $\gcd(v,n)$.
The same denominator argument gives the following result for quotient groups.

\begin{theorem}\label{t:quotient}
Assume that $U$ is a torsion unit. Let $N$ be a subgroup of $G$ such that $|G/N|$ is coprime to $n$, and let
$\rho:\mathbb{Q}[G]\to\mathbb{Q}[G/N]$ be the natural epimorphism. Then there is $h\in G/N$ with
\[
  \rho(D)^{(p)}=h\,\rho(D).
\]
In particular, if $\gcd(v,n)=1$, then $p$ is a multiplier of $D$.
\end{theorem}

\begin{proof}
Put $W=\rho(U)$. By Proposition~\ref{p:integral}(a), $nW\in\Z[G/N]$.
Since $W$ is a torsion unit, its character values are algebraic integers, and the Fourier inversion argument in
Proposition~\ref{p:integral}(c) gives $|G/N|W\in\Z[G/N]$. As $\gcd(n,|G/N|)=1$, there are integers $x,y$ with
$xn+y|G/N|=1$, and hence $W=x(nW)+y(|G/N|W)\in\Z[G/N]$. Moreover, $WW^{(-1)}$ is the identity and the coefficients of $W$ sum to $1$.
The sum-of-squares argument in Proposition~\ref{p:integral}(b) therefore gives $W=h$ for some $h\in G/N$.
Applying $\rho$ to $D^{(p)}=UD$ gives $\rho(D)^{(p)}=h\,\rho(D)$.
If $\gcd(v,n)=1$, take $N=\{0\}$.
\end{proof}

The step from a torsion unit to a group element in this proof is a special case of classical results on units of
finite order in group rings. For integral group rings of abelian groups this is Higman's theorem \cite{Hig40}. For
coefficient rings in which no prime divisor of the group order is invertible, it is due to Saksonov \cite{Sak71},
see \cite[Theorem~2.1]{Kar80} and \cite[Lemma~3.1]{Muz98}.

The smallest subgroup $N$ admitted in Theorem~\ref{t:quotient} is the product of the Sylow $q$-subgroups of $G$,
where $q$ runs over the prime divisors of $\gcd(v,n)$. Theorem~\ref{t:quotient} shows that the Torsion Multiplier Conjecture
is equivalent to the Multiplier Conjecture if $\gcd(v,n)=1$. If $\gcd(v,n)>1$, it still provides a multiplier for the
image of $D$ in $G/N$. In terms of characters, there is $g\in G$ with $\chi(D^{(p)})=\chi(g)\chi(D)$ for all characters
$\chi$ of $G$ whose order is coprime to $n$. Proposition~\ref{p:integral}(c) has a further consequence.

\begin{corollary}\label{c:lambda}
Assume that $U$ is a torsion unit, and put $n'=n/\gcd(v,n)$. Then
\[
  |D^{(p)}\cap(D+g)|\equiv\lambda\pmod{n'}\qquad\text{for all }g\in G.
\]
If $n'>\lambda$, then $p$ is a multiplier of $D$.
\end{corollary}

\begin{proof}
Put $Y=\gcd(v,n)\,U$. Then $Y\in\Z[G]$ and $nU=n'Y$ by Proposition~\ref{p:integral}, which gives the congruence. The
coefficients of $nU$ are at least $-\lambda$. If $n'>\lambda$, the coefficients of $Y$ are thus nonnegative integers.
Their sum is $\gcd(v,n)$, and the sum of their squares is $\gcd(v,n)^2$, since $UU^{(-1)}$ is the identity. Hence $Y$
has only one nonzero coefficient, and $U\in G$.
\end{proof}

For the $(765,192,48)$ difference set $E$ of Remark~\ref{r:Uexplicit} and $p=2$, we have $n'=16$, and the numbers
$|E^{(2)}\cap(E+g)|$ are $32$, $48$, $64$ and $80$.

By Corollary~\ref{c:lambda}, the Torsion Multiplier Conjecture implies the following statement: if $n'>\lambda$, then
every prime divisor of $n$ that does not divide $v$ is a multiplier of $D$. This statement contains the Second
Multiplier Theorem \cite{Hall56,Men60}. Indeed, let $n_1$ be a divisor of $n$ with $\gcd(n_1,v)=1$ and
$n_1>\lambda$. Then $n_1$ divides $n'$, hence $n'>\lambda$, and every prime divisor of $n_1$ is a multiplier of
$D$. So is every integer that is congruent to a power of such a prime modulo the exponent of $G$, and this
contains the assertion of the Second Multiplier Theorem.

The next result gives a sufficient condition for the Torsion Multiplier Conjecture.

\begin{proposition}\label{p:criterion}
Suppose that every character $\chi$ of $G$ satisfies $\chi(D)=a\varepsilon x$, where $a$ is an integer, $\varepsilon$ is a
root of unity, and $x\in\Z[\zeta_v]$ is such that $x\overline{x}$ is a power of $p$. Then $U$ is a torsion unit.
\end{proposition}

\begin{proof}
We have $\chi(U)=\sigma_p(\chi(D))/\chi(D)=\sigma_p(\varepsilon)\sigma_p(x)/(\varepsilon x)$. Since $p\nmid v$, the
automorphism $\sigma_p$ fixes every prime ideal of $\Z[\zeta_v]$ above $p$, and the ideal generated by $x$ is a product of
such prime ideals. Hence $\sigma_p(x)/x$ is a unit. All its algebraic conjugates have absolute value $1$, so it is a root of
unity, and the assertion follows from Proposition~\ref{p:forms}.
\end{proof}

\begin{remark}\label{r:known}
(a) Proposition~\ref{p:criterion} applies if $n$ is a power of $p$. In this case $\gcd(v,n)=1$, and we recover the known fact
that $p$ is a multiplier of $D$.

(b) Proposition~\ref{p:criterion} applies to the difference sets $E$ of Section~\ref{s:mult}. Indeed, by the proof of
Theorem~\ref{t:main}, by Remark~\ref{r:variants} and by \eqref{e:rootform}, every character value of $E$ is the product of an
integer, a root of unity and a character value $x$ of the relative difference set $R$, and $x\overline{x}$ is a power
of $p$ by Lemma~\ref{l:inv}(b). This proves again that $U$ is a torsion unit in Theorem~\ref{t:U}. The argument uses only the
absolute values of the character values of $R$. It does not use $R^{(p)}=R$, and it is not affected by translations
of the blocks $B_t$.

(c) For the classical families of difference sets with $\gcd(v,n)>1$, that is, for Hadamard, McFarland, Spence,
Davis--Jedwab and Chen difference sets, see \cite{JS97,DJ99}, every prime divisor of $n$ divides $v$. The same holds for all
difference sets with $\gcd(v,n)>1$ whose existence is recorded in \cite{LJ}. So neither conjecture says anything about
these difference sets, and the difference sets of Theorem~\ref{t:A} are  the first examples with $\gcd(v,n)>1$ on
which the Multiplier Conjecture can be tested at all.

(d) Variations preserving the character-value factorisation in Proposition~\ref{p:criterion} cannot produce a
counterexample to the Torsion Multiplier Conjecture. Any counterexample requires a character $\chi$ of $G$ and a
prime $q\ne p$ dividing $n$ such that the contribution of
the prime ideals above $q$ to the ideal generated by $\chi(D)$ is not fixed by $\sigma_p$.
\end{remark}

The Torsion Multiplier Conjecture is a statement about group ring elements with coefficients $0$ and $1$. It fails for
other solutions of the equation $XX^{(-1)}=n+\lambda G$, as the example of McFarland \cite[Section~19]{McF70}
mentioned in the introduction shows.

\begin{remark}\label{r:mcf}
Let $G=\Z_7\times\Z_{13}$ and put
\[
  A=\{1,2,4\}-\{0\}\in\Z[\Z_7],\qquad B=\{1,3,9\}+\{4,10,12\}-\{7,8,11\}\in\Z[\Z_{13}],\qquad F=AB.
\]
Then $AA^{(-1)}=4$, $BB^{(-1)}=9$ and $FF^{(-1)}=36$. The element $X=F+G$ has coefficients $0$, $1$ and $2$, and it
satisfies $XX^{(-1)}=36+103\,G$. This has the same algebraic form as the difference-set equation, with $n=36$ and
$\lambda=103$, although $X$ is not a $0,1$-valued group-ring element. Both $2$ and $3$ divide $n$, but not $|G|=91$.
Let $\chi=\chi_1\otimes\chi_2$ be a character of $G$
of order $91$. Then $\chi(X)=\chi_1(A)\chi_2(B)$. Here $\chi_1(A)=\bigl((1\pm\sqrt{-7})/2\bigr)^2$ generates the square of
one of the two prime ideals of $\Z[\zeta_7]$ above $2$, and $\zeta_7\mapsto\zeta_7^3$ interchanges these two prime
ideals. Moreover, $\chi_2(B)$ generates the square of a product of two of the four prime ideals of $\Z[\zeta_{13}]$
above $3$, and $\zeta_{13}\mapsto\zeta_{13}^2$ permutes these four prime ideals cyclically. Hence neither
$X^{(2)}X^{-1}$ nor $X^{(3)}X^{-1}$ is a torsion unit.
\end{remark}

However, in McFarland's example, the character values are products of character values of two elements that 
come from
complementary direct factors of $G$, and such a scheme is unlikely to produce
counterexamples to the Torsion Multiplier Conjecture.

\section*{AI USE DECLARATION}
The ideas of this paper, in particular the construction and the Torsion Multiplier Conjecture, are due to the authors.
The AI systems Claude Fable 5.2 and ChatGPT-6 Astra were used as assistants for computer searches, for drafting
and checking proofs, and for editing.

\section*{Acknowledgments}
The research of Tao Feng is supported by the National Key R\&D Program of China under grant number 2025YFA1017700
and by the National Natural Science Foundation of China under grant number 12225110. The research of Qing Xiang is
supported by the National Key R\&D Program of China under grant number 2025YFA1017700.


\end{document}